\documentclass[
a4paper,
11pt, 
DIV=14,
toc=bibliography, 
headsepline, 
parskip=half-,
abstract=true,
]{scrartcl}

\usepackage[english]{babel}
\usepackage[utf8]{inputenc}
\usepackage[T1]{fontenc}
\usepackage{lmodern}
\usepackage[babel=true]{microtype}
\usepackage{mathtools}
\usepackage{amssymb}
\usepackage{amsthm}
\usepackage{scrlayer-scrpage} 
\usepackage{enumitem}
\usepackage{tikz} 
\usepackage{tikz-3dplot}      

\ihead{M.\,Karpukhin, M.\,B.\,Schulz, H.\,Tran} 
\ohead{\csname @title\endcsname}
\setkomafont{pageheadfoot}{\footnotesize}

\providecommand{\R}{\mathbb{R}}
\providecommand{\Z}{\mathbb{Z}}
\providecommand{\N}{\mathbb{N}}
\providecommand{\B}{\mathbb{B}}
\providecommand{\Sp}{\mathbb{S}} 
\providecommand{\cA}{\mathcal{A}} 
\providecommand{\spec}{\mathrm{S}}
\providecommand{\ener}{\mathrm{E}}
\providecommand{\fixed}{\mathrm{D}}      
\providecommand{\area}{\mathrm{A}}
\providecommand{\jacobi}{\mathrm{J}}
\providecommand{\DF}{\mathcal{S}_{\mathrm{tt}}}
\providecommand{\reflection}{\mathsf{R}}

\DeclarePairedDelimiter\abs{\lvert}{\rvert}

\DeclarePairedDelimiter\brt{\langle}{\rangle} 
\DeclarePairedDelimiter\interval{]}{[}
\DeclarePairedDelimiter\Interval{[}{[}

\DeclareMathOperator{\Ogroup}{O}  
  
\DeclareMathOperator{\ind}{ind}
\DeclareMathOperator{\nul}{nul} 
\DeclareMathOperator{\Ind}{\mathcal{I}}
\DeclareMathOperator{\Nul}{\mathcal{N}}
\DeclareMathOperator{\tr}{tr}
\DeclareMathOperator{\Fix}{Fix}
\DeclareMathOperator{\Hom}{Hom}

\DeclareMathOperator{\divop}{div}
\DeclareMathOperator{\II}{I\hspace*{-.5pt}I}

\usetikzlibrary{positioning,plotmarks} 
\pgfmathsetmacro{\picscale}{0.54}
\providecommand{\FBMS}[2][\picscale]{\draw(0,0,0)node[inner sep=0]{\includegraphics[width=#1\textwidth]{#2}};}
\pgfmathsetmacro{\thetaO}{72} 
\pgfmathsetmacro{\phiO}{90-45/2} 
\tdplotsetmaincoords{\thetaO}{\phiO}
\newenvironment{unitball}[1][\picscale]{%
\begin{tikzpicture}[scale={#1*\textwidth/2cm},tdplot_main_coords,line cap=round,line join=round,semithick,baseline={(0,0,0)}]
\pgfmathsetmacro{\laengeA}{-135-45/2+\phiO}
\pgfmathsetmacro{\laengeB}{\laengeA+45}
\begin{scope}[black!30]
\path[tdplot_screen_coords,inner color=white,outer color=cyan!5!black!20](0,0)circle(1);
\foreach\laengengrad in {\laengeA,\laengeB,...,\phiO}{
\tdplotsetthetaplanecoords{\laengengrad}
\pgfmathsetmacro{\start}{-atan( 1/(tan(\thetaO)*( cos(\laengengrad)*sin(\phiO)-cos(\phiO)*sin(\laengengrad))))}
\tdplotdrawarc[tdplot_rotated_coords]{(0,0,0)}{1}{180+\start}{360+\start}{}{}
}
\foreach\breitengrad in {-60,-30,...,60}{
\pgfmathsetmacro{\breitenkreisradius}{cos(\breitengrad)}
\pgfmathsetmacro{\hoehe}{sin(\breitengrad)}\tdplotdrawarc{(0,0,\hoehe)}{\breitenkreisradius}{0}{360}{}{}
}
\end{scope}
}{\begin{scope}[black]
\foreach\laengengrad in {\laengeA,\laengeB,...,\phiO}{
\tdplotsetthetaplanecoords{\laengengrad}
\pgfmathsetmacro{\start}{-atan( 1/(tan(\thetaO)*( cos(\laengengrad)*sin(\phiO)-cos(\phiO)*sin(\laengengrad))))}
\tdplotdrawarc[tdplot_rotated_coords]{(0,0,0)}{1}{\start}{180+\start}{}{}
} 
\foreach\breitengrad in {-60,-30,...,60}{
\pgfmathsetmacro{\breitenkreisradius}{1*cos(\breitengrad)}
\pgfmathsetmacro{\hoehe}{1*sin(\breitengrad)}
\pgfmathsetmacro{\visiblerange}{acos(-sign(\breitengrad)*min(1,abs(tan(\breitengrad)*tan(90-\thetaO)))  )}
\ifdim\visiblerange pt>0pt
\tdplotdrawarc{(0,0,\hoehe)}{\breitenkreisradius}{\phiO-90+\visiblerange}{\phiO-90-\visiblerange}{}{}
\fi
}
\draw[tdplot_screen_coords] (0,0) circle (1);
\end{scope}%
\end{tikzpicture}%
}
\makeatletter
\tikzset{
    scale plot marks/.is choice,
    scale plot marks/true/.style={},	
    scale plot marks/false/.code={
        \def\pgfuseplotmark##1{\pgftransformresetnontranslations\csname pgf@plot@mark@##1\endcsname}
    },
every mark/.append style={scale plot marks=false},
bullet/.style={mark=*,mark size=1.25pt},
}
\makeatother
\definecolor{FarbeA}{cmyk}{0,0.5,1,0}
\definecolor{FarbeB}{cmyk}{1,0.5,0,0}	
\definecolor{FarbeC}{cmyk}{1,0,0.5,0}	
 
\usepackage[
pdftitle={Morse index of the genus one critical catenoid},
pdfauthor={Mikhail Karpukhin, Mario B. Schulz and Hung Tran}, 
pdfborder={0 0 0},
]{hyperref}

\theoremstyle{plain}
\newtheorem{theorem}{Theorem}[section] 
\newtheorem{lemma}[theorem]{Lemma}
\newtheorem{corollary}[theorem]{Corollary}  
\newtheorem{proposition}[theorem]{Proposition} 
 
\theoremstyle{remark}
\newtheorem{remark}[theorem]{Remark}  

\numberwithin{equation}{section} 

\title{Morse index of the genus one critical catenoid} 
\author{Mikhail Karpukhin, Mario B. Schulz and Hung Tran}
\date{\vspace*{-4ex}} 

\newcommand\printaddress{{%
\setlength{\parindent}{17pt}
\small
\smallskip
\par
{\scshape Mikhail Karpukhin}
\newline
University College London, 
Department of Mathematics, 
25 Gordon Street, London, WC1H 0AY, UK
\newline
\textit{E-mail address:} 
\texttt{m.karpukhin@ucl.ac.uk}
\par\medskip
{\scshape Mario B. Schulz}
\newline 
Università di Trento, 
Dipartimento di Matematica, 
via Sommarive 14, 
38123 Povo di Trento, 
Italy 
\newline
\textit{E-mail address:} 
\texttt{mario.schulz@unitn.it}
\par\medskip
{\scshape Hung Tran}
\newline
Texas Tech University, 
Department of Mathematics and Statistics, 
Lubbock, TX 79409, USA
\newline
\textit{E-mail address:} 
\texttt{hung.tran@ttu.edu}
\par
}}      

\begin{document}

\maketitle

\begin{abstract} 
We prove that any properly embedded free boundary minimal surface of genus one with two boundary components in the three-dimensional Euclidean unit ball which is invariant under reflection across the three coordinate planes has Morse index $6$ and nullity $3$.
In particular, we compute the Morse index and nullity of the genus one critical catenoid independently of its construction.
The proof combines a refinement of the representation-theoretic comparison between the second variations of area and energy with an analysis of nodal domains and umbilics. 
\end{abstract}

\section{Introduction}

Critical points of the area functional defined on surfaces in the Euclidean unit ball $\B^3$ with boundary constrained to the unit sphere $\partial\B^3$ are called \emph{free boundary minimal surfaces} in $\B^3$.
Such critical points are necessarily unstable in the sense that there exist nontrivial subspaces of admissible normal variations on which the second variation of area is negative definite.
The maximal dimension of such a subspace is called the \emph{Morse index} of the free boundary minimal surface.
Due to this instability, the existence of most known examples is proven using methods such as min-max theory 
\cite{KetoverFBMS,CarlottoFranzSchulz2022,FranzSchulz2026,FranzKetoverSchulz}, 
gluing techniques \cite{FolhaPacardZolotareva2017,KapouleasLi2021,KapouleasZou2021,KapouleasWiygul2023,CarlottoSchulzWiygul2025Stackings,CarlottoSchulzWiygul2025Nonuniqueness} 
or Steklov eigenvalue optimisation \cite{KarpukhinKusnerMcGrathStern,KarpukhinStern2024}. 
Further properties of the resulting surfaces, such as their Morse index, are usually hard to determine. 
Until very recently, the only examples in $\B^3$ with known Morse index were the equatorial disc with Morse index $1$ and the critical catenoid with Morse index $4$ \cite{Devyver2019,SmithZhou2019,Tran2020}.
It was also known that any other free boundary minimal surface in $\B^3$ has Morse index at least $4$ by \cite{Devyver2019} and that there exists an example with Morse index $5$ by \cite[§\,2]{FranzSchulz2026} based on \cite{Chu2023}. 

In \cite{KarpukhinSchulz,Tran}, the authors developed a representation-theoretic approach to compute the Morse index of minimal surfaces in terms of their topology and symmetry group.
A key feature of this approach is that one can prove sharp Morse index bounds independently of how the surfaces in question were constructed. For example, by \cite[Theorem 1.5]{KarpukhinSchulz}, any properly embedded free boundary minimal surface in $\B^3$ of genus $1$ with connected boundary and antiprismatic symmetry group of order $8$  has Morse index $5$ and nullity $3$. 
Moreover, it was shown independently in \cite[Theorem 1.1]{KarpukhinSchulz} and \cite[Theorem 1.3]{Tran} that for all $3\leq k\in\N$, free boundary minimal $k$-noids in $\B^3$ with prismatic symmetry group of order $4k$ have Morse index $2k$ and nullity $3$. 

It would be natural to order the known examples of free boundary minimal surfaces in $\B^3$ by increasing area.
However, for most examples other than the equatorial disc and the critical catenoid, only coarse rigorous area bounds are available.
Exceptions are the free boundary minimal surfaces of genus zero with trivial symmetry group constructed recently in \cite[Theorems~1.1 and~1.2]{PlattSchulzWood}. 
Their construction yields sufficient quantitative information to estimate their areas to high precision and to prove that the surface with $61$ boundary components has Morse index equal to $180$.
While the equatorial disc is known to have least area among all free boundary minimal surfaces in $\B^3$ by \cite[Theorem~5.4]{FraserSchoen2011}, it remains open whether the critical catenoid has least area among the nonflat examples.
Based in part on numerical simulations, the first five free boundary minimal surfaces in the conjectural ordering proposed in \cite[Table~1]{FranzKetoverSchulz} are the equatorial disc, the critical catenoid, the punctured torus $M_1\subset\B^3$ from \cite{CarlottoFranzSchulz2022}, the genus one catenoid from \cite[Theorem~1.1]{FranzKetoverSchulz} and the free boundary minimal trinoid from \cite[§\,5]{FranzSchulz2026}  
(cf.~\cite[Table~1]{ChenOsting} for numerical area computations).
Of these five examples, only the Morse index of the genus one critical catenoid remains to be determined. 
This motivates our main result:
 
\begin{theorem}
\label{thm:main}
Let $\Theta\subset\B^3$ be any properly embedded free boundary minimal surface of genus $1$ with $2$ boundary components which is invariant under reflection across the three coordinate planes.
Then $\Theta$ has Morse index equal to $6$ and nullity $3$. 
\end{theorem}
  
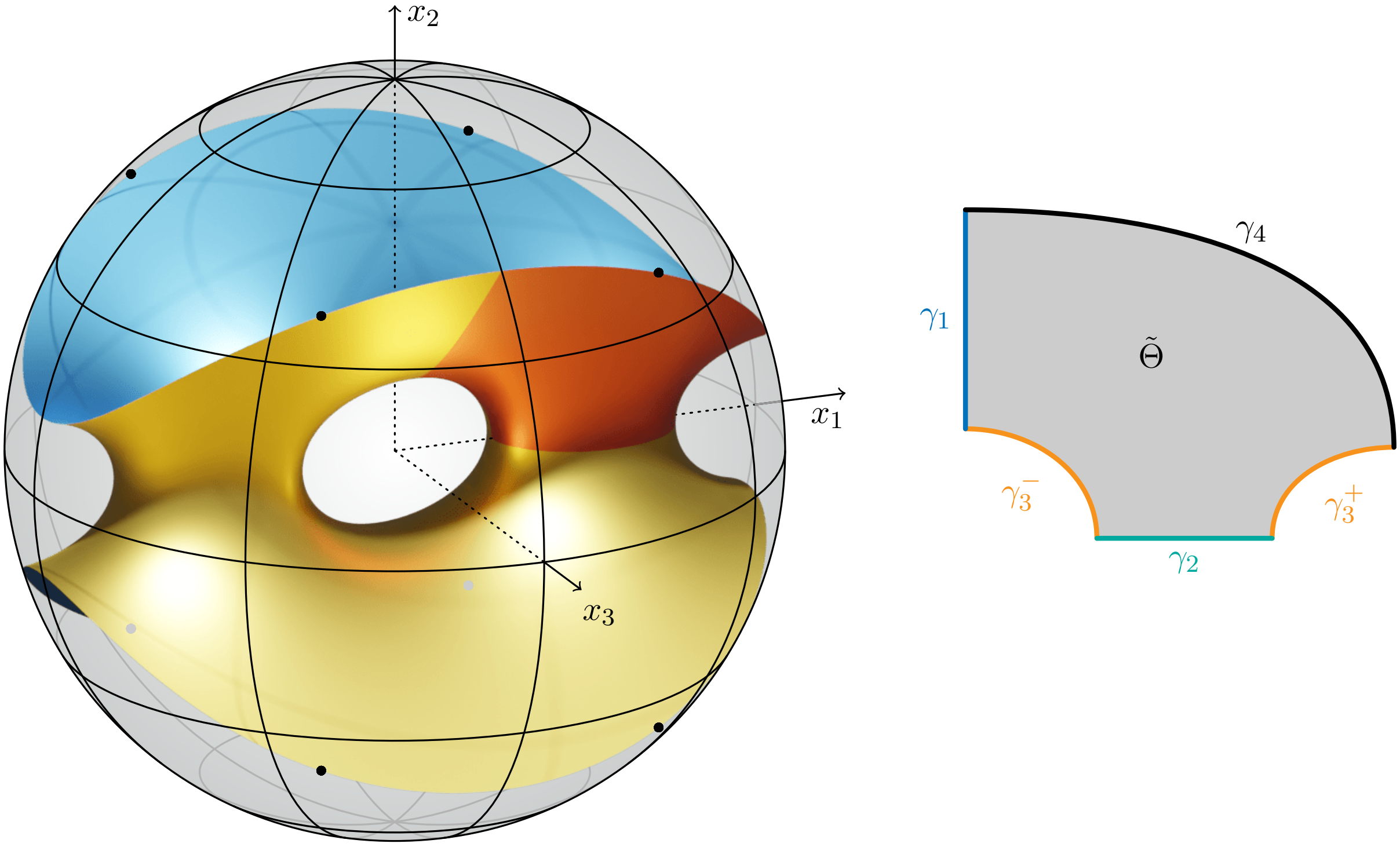
\begin{figure}%
\centering
\begin{unitball}
\draw[dotted]
(0,0,0)--(0,0,0.209594853515861)
(0,0.269050102990999,0)--(0,1,0)
;
\FBMS{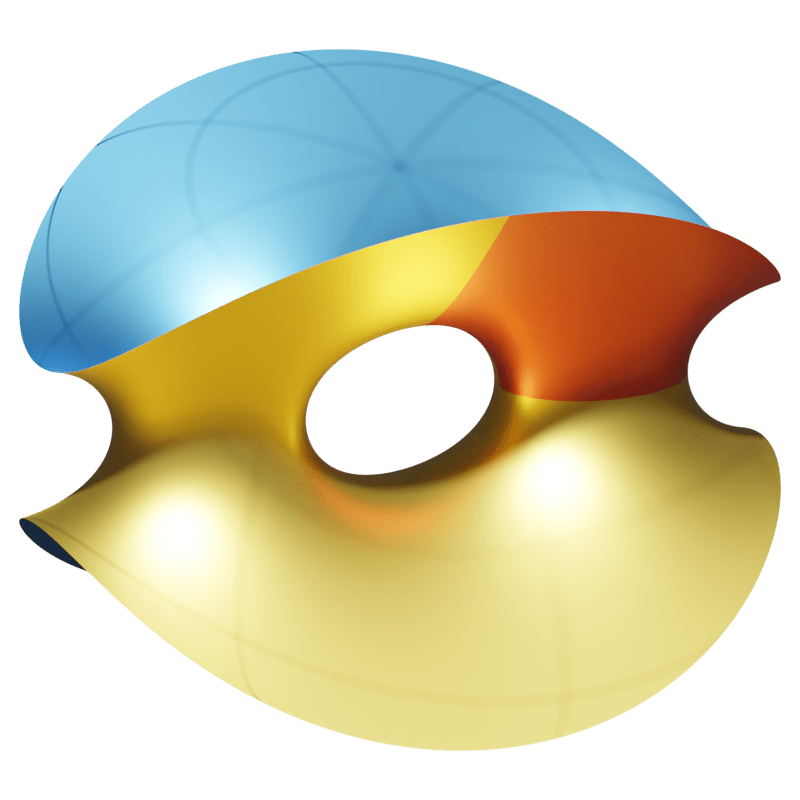}
\draw[dotted]
(0,0,0)--(1,0,0)
(0,0,0)--(0,0.269050102990999,0)
(0,0,0.44)--(0,0,1);
\draw[->](1,0,0)--++(0.25,0,0)node[below right={1ex and 0},inner sep=0]{$x_3$};
\draw[->](0,1,0)--++(0,0.25,0)node[below left={1ex and 0},inner sep=0]{$x_1$};
\draw[->](0,0,1)--++(0,0,0.2)node[below right,inner sep=0]{~$x_2$};
\begin{scope}[black!40]
\clip[tdplot_screen_coords](0,0)circle(1);
\draw[->](0,1,0)--++(0,0.25,0);
\end{scope}
\begin{scope}[black]
\draw plot[bullet](0.637075,0.467909,0.612512); 
\draw plot[bullet](0.637075,-0.467909,0.612512); 
\draw plot[bullet](-0.637075,0.467909,0.612512); 
\draw plot[bullet](-0.637075,-0.467909,0.612512); 
\draw plot[bullet](0.637075,0.467909,-0.612512); 
\draw plot[bullet](0.637075,-0.467909,-0.612512);  
\draw[black!20] plot[bullet](-0.637075,0.467909,-0.612512); 
\draw[black!20] plot[bullet](-0.637075,-0.467909,-0.612512);  
\end{scope} 
\end{unitball} 
\hfill
\begin{tikzpicture}[line cap=round,line join=round,baseline={(0,1)},scale=5]
\coordinate(P1)at(90:0.75);
\coordinate(P2)at(90:0.25);
\coordinate(P3)at( 0:0.3);
\coordinate(P4)at( 0:0.7);
\coordinate(P5)at(12:1);
\fill[black!20]
(P1)to(P2)
to[out=0,in=90](P3)
to(P4)
to[out=90,in=180](P5)
to[out=90,in=0]cycle
;
\draw[FarbeA,ultra thick]
(P2)to[out=0,in=90]node[midway,below left]{$\gamma_3^-$}(P3)
(P4)to[out=90,in=180]node[midway,below right]{$\gamma_3^+$}(P5)
;
\draw[FarbeC,ultra thick]
(P3)to node[midway,below]{$\gamma_2$}(P4)
;
\draw[FarbeB,ultra thick]
(P1)to node[midway,left]{$\gamma_1$}(P2)
;
\draw[black,ultra thick]
(P5)to[out=90,in=0]
node[midway,above]{$\gamma_4$}(P1)
;
\draw(45:0.6)node{$\tilde\Theta$};
\end{tikzpicture}
\caption{Simulation of a genus one catenoid $\Theta\subset\B^3$ with $8$ boundary umbilics and structure of its fundamental domain $\tilde\Theta$, following the convention of \cite[Figure~1]{FranzKetoverSchulz}.}%
\label{fig:g1b2}%
\end{figure}   

\begin{remark}
Conjecturally \cite[Table~1]{FranzKetoverSchulz}, 
the free boundary minimal surface $\Sigma\subset\B^3$ of genus $1$ with $2$ boundary components and just two coordinate planes of reflection constructed in \cite{KarpukhinKusnerMcGrathStern} has Morse index equal to $7$. 
This indicates that the symmetry assumption in Theorem~\ref{thm:main} cannot be relaxed. 
\end{remark}

\begin{remark}[Isoindex pair in $\B^3$]
By \cite{KarpukhinSchulz,Tran}, the free boundary minimal trinoid constructed in \cite[§\,5]{FranzSchulz2026} (cf.~\cite[Remark~1.2]{FranzKetoverSchulz}) has Morse index equal to $6$.
By Theorem~\ref{thm:main}, the genus one catenoid constructed in \cite[Theorem~1.1]{FranzKetoverSchulz} has the same Morse index. 
\end{remark}

\paragraph{Proof outline.} 
Our proof of Theorem~\ref{thm:main} begins with the representation-theoretic bounds from~\cite{Tran,KarpukhinSchulz}, based on the equivariant
comparison between area and energy indices. 
Combined with elementary spectral arguments, these imply that the Morse index of $\Theta$ is between $5$ and $7$. 
The key new ingredient is an analysis of the fixed boundary
index and nullity in the relevant symmetry classes, which
we use to sharpen both bounds. 
In Theorem~\ref{thm:equivariant_index_nullity_bounds}, we also obtain new representation-theoretic bounds for the sum of the Morse index and nullity in a more general setting.

Stability properties with fixed boundary enter the argument in two
complementary ways. Fixed boundary stability rules out
interior nodal domains of eigenfunctions with negative
eigenvalue, helping us to exclude sign-changing eigenfunctions
for certain parities. Conversely, a nonzero fixed
boundary index yields lower bounds for the area index
through the relation between the Dirichlet spectrum and
the Dirichlet-to-Neumann map;
see, for example,~\cite{Friedlander1991,Tran2020}.

The required fixed boundary estimates rely on the geometry
of $\Theta$. With respect to two of the three coordinate
planes, $\Theta$ is a basic reflection surface in the sense
of~\cite{KarpukhinKusnerMcGrathStern}. This gives graphicality
over those planes and implies fixed boundary stability.
For the third coordinate plane, $\Theta$ is not graphical.
In this case, we establish fixed boundary instability by
analysing the umbilic points and their relation to the
convexity of the boundary and coordinate plane sections.
Applying the two spectral mechanisms in the appropriate
parity classes then completes the proof.

\paragraph{Acknowledgments.}
This work is supported by ERC grant (EOaMS 101219977). 
Funded by the European Union. 
Views and opinions expressed are however those of the authors only and do not necessarily reflect those of the European Union or the European Research Council. 
Neither the European Union nor the granting authority can be held responsible for them.

\section{Geometric and variational setup}
\label{sec:setup}

We consider the group $G=\Z_2\times\Z_2\times\Z_2$ with generators $\reflection_1,\reflection_2,\reflection_3$.
Since these generators are commuting involutions, all irreducible representations of $G$ are, up to isomorphism, of the form
\begin{align*}
r\colon G&\to\Ogroup(1)\cong\{\pm1\},
\end{align*}
where $r(\reflection_i)=\epsilon_i\in\{\pm1\}$ for $i\in\{1,2,3\}$.
We denote each such irreducible representation by its parity $\epsilon_1\epsilon_2\epsilon_3$. 
Let $\rho\colon G\to\Ogroup(3)$ be the orthogonal representation in which $\rho(\reflection_i)$ is the reflection across the coordinate plane $\{x_i=0\}$ for $i\in\{1,2,3\}$.
In the notation of \cite{KarpukhinSchulz}, the isomorphism class of $\rho$ is
\begin{align}\label{eqn:cA_rho}
\cA_\rho&=(-++)\oplus(+-+)\oplus(++-).
\end{align}
Throughout the remainder of this article, let $\Theta\subset\B^3$ be \emph{any} properly embedded free boundary minimal surface of genus $1$ with $2$ boundary components which is invariant under $\rho(G)$.
We equip $\Theta$ with the induced metric $g$ and consider the intrinsic isometric action of $G$ on $(\Theta,g)$ obtained by restricting the ambient action.
Let $\Omega=\{x\in\B^3\mid x_1,x_2,x_3\geq0\}$ be the first octant as in \cite[§\,3]{FranzKetoverSchulz}, and let 
\begin{align}\label{eqn:fundamental_domain}
\tilde\Theta&\vcentcolon=\Theta\cap\Omega.
\end{align}

\begin{proposition}[Fundamental domain]
\label{prop:fundamental_domain}
The surface $\Theta\subset\B^3$ intersects each of the three coordinate planes orthogonally.
Moreover, after relabelling the coordinate axes as in Figure~\ref{fig:g1b2} if necessary, $\tilde\Theta$ is a disc with piecewise smooth boundary consisting of five edges, in cyclic order
\begin{align*}
\gamma_1&\subset\{x_1=0\}, &
\gamma_3^-&\subset\{x_3=0\}, &
\gamma_2&\subset\{x_2=0\}, &
\gamma_3^+&\subset\{x_3=0\}, &
\gamma_4&\subset\partial\B^3.
\end{align*}
The adjacent edges meet at right angles.
In particular, $\tilde\Theta$ intersects the $x_1$-axis at the two endpoints of $\gamma_2$, with opposite unit normals.
\end{proposition}
 
\begin{proof}
The claims follow by the same arguments as in the proofs of \cite[Propositions~3.2 and~3.4]{FranzKetoverSchulz}.
\end{proof} 

\begin{corollary}
\label{cor:relative_orientation}
Any global unit normal vector field $\nu$ on $\Theta$ is $G$-equivariant.
In particular, the relative orientation representation of $G$ defined in {\normalfont\cite[Definition~3.14]{KarpukhinSchulz}} is trivial for $\Theta$.
\end{corollary}

\begin{proof}
Since $\Theta\subset\B^3$ is properly embedded, it admits a global unit normal field $\nu$.
By Proposition~\ref{prop:fundamental_domain} and connectedness of $\Theta$, we have $\nu(\gamma x)=\rho(\gamma)\nu(x)$
for all $\gamma\in G$ and $x\in\Theta$.
\end{proof} 

\paragraph{Indices and nullities.}
Let $\II$ denote the second fundamental form of $\Theta\subset\B^3$.
For $u,v\in C^\infty(\Theta)$ and $V,W\in C^\infty(\Theta,\R^3)$, we consider the following quadratic forms, as in \cite[(2.3), (2.4) and~(3.24)]{KarpukhinSchulz}:
\begin{align}
\label{eqn:20261104a}
Q_\jacobi(u,v)
&\vcentcolon=\int_\Theta\bigl(\brt{\nabla u,\nabla v}-\abs{\II}^2uv\bigr)
-\int_{\partial\Theta}uv,\\
\label{eqn:spectral_form}
Q_\spec(u,v)
&\vcentcolon=\int_\Theta\brt{\nabla u,\nabla v}
-\int_{\partial\Theta}uv,\\
\label{eqn:energy_form}
Q_\ener(V,W)
&\vcentcolon=\int_\Theta\brt{dV,dW}_g
-\int_{\partial\Theta}\brt{V,W}.
\end{align}
The \emph{scalar Jacobi form} $Q_\jacobi(u,u)$ defined in \eqref{eqn:20261104a} computes the second variation of area along an admissible variation of $\Theta$ with initial velocity $u\nu$, as shown in the proof of \cite[Proposition~3.16]{KarpukhinSchulz}. 
Fixing the metric $g$ on $\Theta$, the inclusion $\Theta\hookrightarrow\B^3$ is a critical point of the Dirichlet energy \cite[(2.2)]{KarpukhinSchulz} and its second variation is given by the \emph{energy form} \eqref{eqn:energy_form} restricted to vector fields $V$ satisfying $\brt{V,x}=0$ along $\partial\Theta$, as in \cite[Definition~2.2]{KarpukhinSchulz}. 
It is related to the \emph{spectral form} \eqref{eqn:spectral_form} by \cite[Remark~2.6]{KarpukhinSchulz}. 
This leads to the following notions of index and nullity for $\Theta$. 
\begin{itemize} 
\item The \emph{area index}, or Morse index, $\ind_\area(\Theta)$ is the maximal dimension of a subspace of $C^\infty(\Theta)$ on which $Q_\jacobi$ is negative definite \cite[Definition~3.6]{KarpukhinSchulz}.
\item The \emph{fixed boundary index} $\ind_\fixed(\Theta)$ is the maximal dimension of a space of smooth functions vanishing along $\partial\Theta$ on which $Q_\jacobi$ is negative definite. 
\item The \emph{energy index} $\ind_\ener(\Theta)$ is the maximal dimension of a subspace of admissible vector fields on which $Q_\ener$ is negative definite \cite[Definition~2.4]{KarpukhinSchulz}.
\item The \emph{spectral index} $\ind_\spec(\Theta)$ is the maximal dimension of a subspace of $C^\infty(\Theta)$ on which $Q_\spec$ is negative definite \cite[Definition~2.5]{KarpukhinSchulz}.
Equivalently, it counts the Steklov eigenvalues strictly below $1$ with multiplicity \cite[Remark~2.7]{KarpukhinSchulz}.
\end{itemize}
The corresponding nullities $\nul_\area(\Theta)$, $\nul_\fixed(\Theta)$, $\nul_\ener(\Theta)$ and $\nul_\spec(\Theta)$ are the dimensions of the kernels of the respective quadratic forms restricted to the respective spaces. 
In particular, $\nul_\spec(\Theta)$ is the multiplicity of the Steklov eigenvalue $1$.

On the fundamental domain $\tilde\Theta$ defined in \eqref{eqn:fundamental_domain}, we consider the quadratic form
\begin{align}
\label{eqn:20261104b}
\tilde Q_\jacobi(u,v)
&\vcentcolon=\int_{\tilde\Theta}\bigl(\brt{\nabla u,\nabla v}-\abs{\II}^2uv\bigr)
-\int_{\gamma_4}uv
\end{align}
and its continuous extension to $W^{1,2}(\tilde\Theta)$, with boundary conditions understood in the trace sense.
 
\paragraph{Parity indices and nullities.} 
Following \cite[(2.9) and~(2.10)]{KarpukhinSchulz}, the intrinsic and extrinsic actions of $G$ induce representations on the spaces of scalar functions and vector fields along $\Theta$.
For a given parity $r=\epsilon_1\epsilon_2\epsilon_3\in\{\pm\}^3$, the corresponding isotypic components consist of functions $u$ and vector fields $V$ satisfying
\begin{align*}
u\circ\reflection_i&=\epsilon_i\, u, &
V\circ\reflection_i&=\epsilon_i\,\rho(\reflection_i)V
\end{align*}
for $i\in\{1,2,3\}$.
By Corollary~\ref{cor:relative_orientation} and \cite[Proposition~3.16]{KarpukhinSchulz}, a normal vector field $u\nu$ on $\Theta$ has the same parity as the scalar function $u$. 
Following \cite[Definition~2.11]{KarpukhinSchulz}, for each label $\bullet\in\{\area,\fixed,\ener,\spec\}$, we define the \emph{parity index} $\ind_\bullet^r(\Theta)$ and the \emph{parity nullity} $\nul_\bullet^r(\Theta)$ by restricting the respective quadratic form to the corresponding isotypic component of its domain. 
Since the quadratic forms and their respective domains are $G$-invariant, the distinct isotypic components are mutually orthogonal with respect to the corresponding forms.
Consequently, 
\begin{align*}
\ind_\bullet(\Theta)&=\sum_{r\in\{\pm\}^3}\ind_\bullet^r(\Theta), &
\nul_\bullet(\Theta)&=\sum_{r\in\{\pm\}^3}\nul_\bullet^r(\Theta).
\end{align*} 
For each parity $r=\epsilon_1\epsilon_2\epsilon_3\in\{\pm\}^3$, let $\mathcal W^r$ be the space of functions $u\in W^{1,2}(\tilde\Theta)$ which vanish along every edge of $\tilde\Theta$ contained in a coordinate plane $\{x_i=0\}$ with negative $\epsilon_i$.
Moreover, let
\begin{align*}
\mathcal W_\fixed^r&\vcentcolon=\{u\in\mathcal W^r\mid u=0\text{ along }\gamma_4\}.
\end{align*}

The following lemma is a special case of \cite[Lemma~3.5]{CarlottoSchulzWiygul2025Spectral}, where the twisting homomorphism is given by the parity.

\begin{lemma}[{Reduction to the fundamental domain, see e.\,g.~\cite[Lemma~3.5]{CarlottoSchulzWiygul2025Spectral}}]
\label{lem:parity_indices}
For each parity $r\in\{\pm\}^3$, the area parity index $\ind_\area^r(\Theta)$ coincides with the maximal dimension of a subspace of $\mathcal W^r$ on which $\tilde Q_\jacobi$ is negative definite, and $\nul_\area^r(\Theta)$ is equal to the dimension of the kernel of $\tilde Q_\jacobi$ restricted to $\mathcal W^r$.
The corresponding fixed boundary quantities $\ind_\fixed^r(\Theta)$ and $\nul_\fixed^r(\Theta)$ are obtained by replacing $\mathcal W^r$ with $\mathcal W_\fixed^r$.
Moreover, in both cases restriction to $\tilde\Theta$ and extension by reflection with parity $r$ define mutually inverse linear maps between the corresponding eigenspaces for each eigenvalue with respect to the $L^2$-inner products.
In particular, the eigenfunctions on $\tilde\Theta$ are smooth up to the boundary by elliptic regularity on $\Theta$.
\end{lemma}

The following lemma is based on the well-known fact that replacing Dirichlet boundary conditions with Neumann or Robin boundary conditions strictly decreases the eigenvalues, see e.\,g.~\cite[Proposition~2.3]{CarlottoSchulzWiygul2025Indexgrowth}.

\begin{lemma}[Changing boundary conditions]
\label{lem:boundary_conditions}
Let $r,r'\in\{\pm\}^3$ be two parities differing in only one sign, which is negative for $r$ and positive for $r'$.
Then
\begin{align*}
\ind_\area^r(\Theta)+\nul_\area^r(\Theta)&\leq\ind_\area^{r'}(\Theta).
\intertext{Moreover, for every parity $r\in\{\pm\}^3$,}
\ind_\fixed^r(\Theta)+\nul_\fixed^r(\Theta)&\leq\ind_\area^r(\Theta).
\end{align*}
\end{lemma}

\begin{proof}
To prove the first inequality, we set $U=\mathcal W^r$ and $V=\mathcal W^{r'}$, and for the second inequality we set $U=\mathcal W_\fixed^r$ and $V=\mathcal W^r$.
In both cases, $U$ is a subspace of $V$ obtained by imposing an additional Dirichlet condition.
Let $X\subset U$ be a subspace of maximal dimension on which $\tilde Q_\jacobi$ is negative definite and let $K$ denote the kernel of $\tilde Q_\jacobi$ restricted to $U$.
By Lemma~\ref{lem:parity_indices}, it suffices to show that there exists a subspace of $V$ of dimension $\dim X+\dim K$ on which $\tilde Q_\jacobi$ is negative definite.

Let $Y\subset V$ be a subspace of maximal dimension on which $\tilde Q_\jacobi$ is negative definite.
Suppose towards a contradiction that $\dim Y<\dim X+\dim K$.
Then there exists a nonzero function $u\in X\oplus K$ satisfying $\tilde Q_\jacobi(u,v)=0$ for all $v\in Y$.
Since $\tilde Q_\jacobi$ is nonpositive on $X\oplus K$, we have $\tilde Q_\jacobi(u,u)\leq0$. 
By maximality of the dimension of $Y$, the quadratic form $\tilde Q_\jacobi$ is nonnegative on the $\tilde Q_\jacobi$-orthogonal complement of $Y$ in $V$.
In particular, $\tilde Q_\jacobi(u,u)=0$ and polarisation implies that $u$ is $\tilde Q_\jacobi$-orthogonal to the $\tilde Q_\jacobi$-orthogonal complement of $Y$ in $V$.
Since $V$ is the direct sum of $Y$ and its $\tilde Q_\jacobi$-orthogonal complement, $u$ belongs to the kernel of $\tilde Q_\jacobi$ restricted to $V$. 
Hence, $u$ satisfies the Jacobi equation in the interior of $\tilde\Theta$ and the natural boundary conditions associated with $V$.
On each edge along which an additional Dirichlet condition is imposed in $U$, the corresponding boundary condition in $V$ is either the Neumann or the Robin condition.
Since $u\in U$, both $u$ and its conormal derivative vanish along the interior of such an edge.
By unique continuation, we obtain $u=0$, a contradiction.
\end{proof}

\paragraph{Induced functions.}
Let $e_1,e_2,e_3$ denote the standard basis of $\R^3$. 
Given a global unit normal vector field $\nu$ on $\Theta$, we consider the functions
\begin{align}
\label{eqn:test_functions}
\nu_i&\vcentcolon=\brt{e_i,\nu}, &
x^\perp&\vcentcolon=\brt{x,\nu}, &
w_{ij}&\vcentcolon=x_i\nu_j-x_j\nu_i
\end{align}
for $i,j\in\{1,2,3\}$, which can be interpreted as the scalar normal velocities 
induced by translation in the direction $e_i$, 
by dilation about the origin, and (assuming $i<j$) by rotation in the $x_ix_j$-plane, respectively. 

\begin{lemma}
\label{lem:induced_jacobi}
The functions defined in \eqref{eqn:test_functions} have the following properties.
\begin{enumerate}[label={\normalfont(\roman*)},nosep]
\item\label{lem:induced_jacobi-i} 
For every $i,j\in\{1,2,3\}$ with $i\neq j$, we have 
$\nu_i\circ\reflection_i=-\nu_i$ and 
$\nu_i\circ\reflection_j=\nu_i$. 
Moreover,  
\begin{align*}
Q_\jacobi(\nu_i,\nu_i)&=-2\int_\Theta\nu_i^2<0, & 
Q_\jacobi(\nu_i,u)&=0 
\end{align*}
for every $u\in W^{1,2}(\Theta)$ vanishing along $\partial\Theta$. 
\item\label{lem:induced_jacobi-ii} 
The function $x^\perp$ vanishes along $\partial\Theta$ and satisfies
$x^\perp\circ\reflection_1=x^\perp\circ\reflection_2=x^\perp\circ\reflection_3=x^\perp$. 
Moreover, $Q_\jacobi(x^\perp,u)=0$ 
for every $u\in W^{1,2}(\Theta)$ vanishing along $\partial\Theta$.
\item\label{lem:induced_jacobi-iii} 
With the coordinate convention of Figure~\ref{fig:g1b2}, both $\nu_1$ and $x^\perp$ change sign on $\tilde\Theta$.
\item\label{lem:induced_jacobi-iv} 
For distinct $i,j,k\in\{1,2,3\}$ with $i<j$, we have
$w_{ij}\circ\reflection_i=w_{ij}\circ\reflection_j=-w_{ij}$ and 
$w_{ij}\circ\reflection_k=w_{ij}$. 
Moreover, $w_{12},w_{13},w_{23}$ are linearly independent elements of the kernel of $Q_\jacobi$.
\end{enumerate}
\end{lemma}

\begin{proof}
All claims about the parities follow directly from Corollary~\ref{cor:relative_orientation}. 
By \cite[Lemma~3.3]{FranzKetoverSchulz} and \cite[§\,2.3]{Tran2020}, the functions \eqref{eqn:test_functions} satisfy the Jacobi equation in the interior of $\Theta$ in the sense that $Q_\jacobi(\nu_i,u)=0=Q_\jacobi(x^\perp,u)$ for every $u\in W^{1,2}(\Theta)$ vanishing along $\partial\Theta$.
Since ambient rotations also preserve the free boundary condition, we have $Q_\jacobi(w_{ij},u)=0$ for every $u\in W^{1,2}(\Theta)$.
For the computation of $Q_\jacobi(\nu_i,\nu_i)$ we refer to \cite[Theorem~3.1]{FraserSchoen2016} and \cite[Lemma~2.7]{Tran2020}. 

If $\nu_i\equiv0$, then $e_i$ would be everywhere tangent to $\Theta$, implying $\II(e_i,\cdot)=0$ and hence, by minimality, $\II\equiv0$, a contradiction.
The vanishing of $x^\perp$ along $\partial\Theta$ follows from the free boundary condition.
By Proposition~\ref{prop:fundamental_domain}, the $x_1$-axis intersects $\tilde\Theta$ at two points with opposite unit normals $e_1$ and $-e_1$, which implies the sign changes stated in~\ref{lem:induced_jacobi-iii}.

Since $\Theta$ has negative Euler characteristic, it does not admit any nonzero Killing vector field tangent to $\partial\Theta$ by \cite[Remark~3.2]{KarpukhinSchulz}.
Hence, no nonzero vector field induced by an ambient rotation is everywhere tangent to $\Theta$, proving the linear independence in claim~\ref{lem:induced_jacobi-iv}. 
\end{proof}

\begin{lemma}
\label{lem:Steklov}
The first nonzero Steklov eigenvalue of $(\Theta,g)$ is equal to $1$ and the corresponding eigenspace is spanned by the restrictions of the three ambient coordinate functions $x_1,x_2,x_3$ to $\Theta$.
In particular, $\ind_\spec(\Theta)=1$ and $\nul_\spec(\Theta)=3$.  
\end{lemma}

\begin{proof}
The first claim is proved by \cite[Proposition~3.2]{FranzKetoverSchulz}.
With the coordinate convention of Figure~\ref{fig:g1b2}, Proposition~\ref{prop:fundamental_domain} implies that the reflection $\reflection_2$ exchanges the two boundary components of $\Theta$ and $\Theta\cap\{x_2=0\}$ consists of two disjoint simple closed curves. 
The quotient $\Theta/\brt{\reflection_2}$ is thus a connected orientable surface with three boundary components and Euler characteristic $\frac{1}{2}\chi(\Theta)=-1$, hence of genus zero. 
Thus, $(\Theta,\reflection_2)$ is a basic reflection surface in the sense of \cite[Definition~5.4]{KarpukhinKusnerMcGrathStern}.
By \cite[Propositions~5.13 and~5.16]{KarpukhinKusnerMcGrathStern}, the first Steklov eigenspace has dimension at most $3$.
Since it contains the three linearly independent restrictions of the ambient coordinate functions, the remaining claims follow.
\end{proof}

\begin{corollary}[Graphicality]
\label{cor:graphicality}
With the coordinate convention of Figure~\ref{fig:g1b2}, $\Theta\cap\{x_2>0\}$ is a smooth graph over its orthogonal projection onto $\{x_2=0\}$.
In particular, $\nu_2$ does not vanish on $\Theta\cap\{x_2>0\}$.
\end{corollary}

\begin{proof}
As shown in the proof of Lemma~\ref{lem:Steklov}, $(\Theta,\reflection_2)$ is a basic reflection surface and the inclusion $\Theta\hookrightarrow\B^3$ is an isometric immersion by first Steklov eigenfunctions.
Hence, the claims follow from \cite[Lemma~5.39\,(v)]{KarpukhinKusnerMcGrathStern} and its proof.
\end{proof}

\section{Refined representation-theoretic bounds for index and nullity}
\label{sec:general}

In this section we prove the upper bounds required for Theorem~\ref{thm:main} in a somewhat more general setting:
Let $M$ be any compact, connected, orientable surface with negative Euler characteristic.
We consider minimal immersions $x\colon M\to\Sp^3$ if $M$ is closed, respectively free boundary minimal immersions $x\colon M\to\B^3$ if $\partial M\neq\emptyset$. 
In either case, we equip $M$ with the induced metric $g$ and fix a global unit normal vector field $\nu$ along $x$. 
Via $dx$ we may regard tangent vector fields on $M$ as vector fields along $x$.

\paragraph{Variations of the induced metric.}
Given tangent vector fields $Y,Z,W$ on $M$, the Lie derivative of $g$ along $Y$ is given by
$(\mathcal L_Y g)(Z,W)=g(\nabla_ZY,W)+g(Z,\nabla_WY)$. 
Since $\nabla_ZY$ is the tangential projection of $dY(Z)$, we have
\begin{align}\label{eqn:20261204a}
\brt{dY(Z),dx(W)}&=g(\nabla_ZY,W), &
\brt{dx,dY}_g&=\divop_g Y.
\end{align}
For a smooth vector field $V$ along $x$, we denote the trace-free part of the variation of the induced metric by
\begin{align}
\label{eqn:metric_variation}
h_V&\vcentcolon=dV\otimes dx+dx\otimes dV-\brt{dx,dV}_g\,g
\end{align}
as in \cite[(3.13)]{KarpukhinSchulz}. 
Here, $(dV\otimes dx)(Z,W)=\brt{dV(Z),dx(W)}$ and $\brt{dx,dV}_g=\tr_g(dV\otimes dx)$. 
In particular, for tangent vector fields $Y$ on $M$, the identities \eqref{eqn:20261204a} yield
\begin{align}
\label{eqn:lie_derivative}
h_Y&=\mathcal L_Yg-(\divop_g Y)g.
\end{align}

Following \cite[§\,3.1]{KarpukhinSchulz}, we denote by $\DF(M)$ the space of smooth symmetric bilinear forms $h$ on $M$ satisfying
\begin{align}\label{eqn:transverse-traceless}
\tr_g h&=0, &
\divop_g h&=0, &
h(\eta,\cdot)|_{T\partial M}&=0,
\end{align}
where $\eta$ denotes the outward unit conormal along $\partial M$. 
By the $L^2$-orthogonal decomposition of symmetric tensors in \cite[(3.5)]{KarpukhinSchulz}, every smooth trace-free symmetric bilinear form $h$ on $M$ can be written as
\begin{align}
\label{eqn:tt_decomposition}
h&=h_Y+h_0,
\end{align}
where $h_0\in\DF(M)$ and $Y$ is a smooth tangent vector field on $M$ which is tangent to $\partial M$ along the boundary.
Since $M$ has negative Euler characteristic, $Y$ is uniquely determined by \cite[Lemma~3.1 and Remark~3.2]{KarpukhinSchulz}. 

\paragraph{Comparison between area and energy.}
In the free boundary case, we consider the quadratic forms \eqref{eqn:20261104a}--\eqref{eqn:energy_form} with $M$ in place of $\Theta$.
In the closed case, we consider instead the quadratic forms $Q_\ener$, $Q_\spec$ and $Q_\jacobi$ as in \cite[(2.3), (2.4) and~(3.23)]{KarpukhinSchulz} with potential $q=\abs{dx}_g^2=2$.
A smooth vector field $V$ along $x$ is admissible if $\brt{V,x}=0$ on $M$ in the closed case, respectively on $\partial M$ in the free boundary case.
For any such $V$, \cite[Lemma~3.7]{KarpukhinSchulz} relates the area and energy quadratic forms by
\begin{align}
\label{eqn:area_energy_comparison}
Q_\jacobi\bigl(\brt{V,\nu},\brt{V,\nu}\bigr)
&=Q_\ener(V,V)-\frac12\int_M\abs{h_V}_g^2.
\end{align} 

\paragraph{Isomorphism classes of representations.}
In this more general setting, we assume that $G$ is a finite group acting on $(M,g)$ by isometries and that $x$ is $G$-equivariant with respect to an orthogonal representation $\rho\colon G\to\Ogroup(d)$ in the sense of \cite[Definition~2.8]{KarpukhinSchulz}, where $d=4$ in the closed case and $d=3$ in the free boundary case.
Following \cite[Definition~2.11]{KarpukhinSchulz}, we denote by $\Ind_\spec(x)$ and $\Nul_\spec(x)$ the isomorphism classes of the representations of $G$ on a $G$-invariant subspace of maximal dimension on which $Q_\spec$ is negative definite, respectively on the kernel of $Q_\spec$.
Similarly, we denote by $\Ind_\area(x)$ and $\Nul_\area(x)$ the corresponding isomorphism classes for the second variation of area on normal vector fields along $x$, as in \cite[§\,3.3]{KarpukhinSchulz}.

By \cite[§\,3.3]{KarpukhinSchulz}, the intrinsic action of $G$ on $M$ induces (by pullback under the inverse isometries) a representation of $G$ on the space $\DF(M)$ of symmetric bilinear forms satisfying \eqref{eqn:transverse-traceless}. 
We denote the isomorphism class of this representation by $\cA_{\mathrm{tt}}$ and that of $\rho$ by $\cA_\rho$. 

Given representations $\rho_1$ and $\rho_2$ of $G$ on finite-dimensional vector spaces $X_1$ and $X_2$, respectively, we write $\cA_{\rho_1}\leq\cA_{\rho_2}$ if $\rho_1$ can be realised as a subrepresentation of $\rho_2$ (see~\cite[Definition~2.13]{KarpukhinSchulz}). 
We denote by $\Hom(\cA_{\rho_1},\cA_{\rho_2})$ the isomorphism class of the natural representation of $G$ on the space $\Hom(X_1,X_2)$ of linear maps given by \cite[(2.12)]{KarpukhinSchulz}.
Moreover, we denote by $\mathfrak{so}(\cA_\rho)$ the isomorphism class of the representation of $G$ on the space $\mathfrak{so}(d)$ of skew-symmetric matrices given by conjugation $B\mapsto\rho(\gamma)B\rho(\gamma)^{-1}$, as in \cite[Definition~2.22]{KarpukhinSchulz}.

The following theorem provides bounds on the sum of the area index and nullity in each isotypic component without requiring control of the energy nullity appearing on the right-hand side of estimate \cite[(3.22)]{KarpukhinSchulz}.
It combines the decomposition of symmetric tensors in \cite[§\,3.1]{KarpukhinSchulz} with the comparison between area and energy in the proof of \cite[Proposition~5.5]{Tran}.
The key observation is that among admissible vector fields whose components are linear combinations of the coordinate functions of $x$, only those induced by ambient rotations yield conformal variations of the induced metric. 

\begin{theorem}
\label{thm:equivariant_index_nullity_bounds}
Given a surface $M$, a minimal immersion $x$ and a finite group $G$ with an orthogonal representation $\rho$ satisfying the assumptions of Section~\ref{sec:general}, there exists an isomorphism class $\cA_W$ of representations of $G$ such that
\begin{align*}
\Nul_\spec(x)&=\cA_\rho\oplus\cA_W, 
&
\Ind_\area(x)\oplus\Nul_\area(x)
&\leq\Hom\bigl(\cA_\rho,\Ind_\spec(x)\oplus\cA_W\bigr)
\oplus\mathfrak{so}(\cA_\rho)\oplus\cA_{\mathrm{tt}}.
\end{align*}
Moreover, we have
$\cA_\rho\leq\Ind_\area(x)$ and $\mathfrak{so}(\cA_\rho)\leq\Nul_\area(x)$. 
\end{theorem}
 
\begin{proof}
Since $M$ has negative Euler characteristic, it does not admit any nonzero Killing vector field tangent to $\partial M$ by \cite[Remark~3.2]{KarpukhinSchulz}.
In particular, $x(M)$ is not contained in a hyperplane through the origin, since rotations within this hyperplane would otherwise induce such Killing vector fields.
By \cite[Remark~2.7]{KarpukhinSchulz}, the coordinate functions $x_1,\ldots,x_d$ are in the kernel of $Q_\spec$.
Hence, $\R^d\to\ker Q_\spec$ given by $v\mapsto\brt{x,v}$ is an injective $G$-equivariant linear map. 
Let $W$ denote the $L^2$-orthogonal complement of its image in $\ker Q_\spec$ and let $\cA_W$ denote the isomorphism class of the induced representation of $G$ on $W$.
Then 
\[
\Nul_\spec(x)=\cA_\rho\oplus\cA_W.
\]
Since ambient rotations preserve minimality and, in the free boundary case, also the free boundary condition, the normal components of the corresponding Killing vector fields are Jacobi fields along $x$.
If $\brt{Bx,\nu}\equiv0$ for some $B\in\mathfrak{so}(d)$, then $Bx=dx(Y)$ for some Killing vector field $Y$ on $M$ which is tangent to $\partial M$ along the boundary since $\brt{Bx,x}=0$.
Hence, $Y\equiv0$ and thus $B=0$ since $x(M)$ spans $\R^d$.
Consequently, the map $B\mapsto\brt{Bx,\nu}\nu$ is an injective $G$-equivariant linear map from $\mathfrak{so}(d)$ to the space of normal Jacobi fields along $x$, which proves the claim 
\[
\mathfrak{so}(\cA_\rho)\leq\Nul_\area(x).
\]
Given $v\in\R^d\setminus\{0\}$, let $\nu_v\vcentcolon=\brt{v,\nu}$.
In the closed case, the admissible variation vector field $V\vcentcolon=v-\brt{v,x}x$ satisfies $Q_\ener(V,V)<0$, see e.g. the proof of \cite[Proposition~2.18]{KarpukhinSchulz}.
Hence, \eqref{eqn:area_energy_comparison} implies $Q_\jacobi(\nu_v,\nu_v)<0$.
In the free boundary case, \cite[Theorem~3.1]{FraserSchoen2016} and \cite[Lemma~2.7]{Tran2020} yield 
\begin{align*}
Q_\jacobi(\nu_v,\nu_v)&=-2\int_M\nu_v^2<0.
\end{align*}
Indeed, if $\nu_v\equiv0$, then $v$ would be everywhere tangent to $x$, implying $\II(v,\cdot)=0$ and hence, by minimality, $\II\equiv0$, a contradiction.
In either case, the map $v\mapsto\nu_v\nu$ is an injective $G$-equivariant linear map from $\R^d$ to the space of normal vector fields along $x$ on whose image the second variation of area is negative definite.
Consequently, 
\[
\cA_\rho\leq\Ind_\area(x).
\]
It remains to prove the upper bound. 
Let $X$ be the direct sum of the space of normal Jacobi fields along $x$ and a $G$-invariant subspace of smooth normal vector fields along $x$ of maximal dimension on which the second variation of area is negative definite.
Let $K\subset X$ be the subspace of normal vector fields $u\nu$ for which $h_{u\nu}$ defined in \eqref{eqn:metric_variation} is $L^2$-orthogonal to $\DF(M)$.
By \cite[Lemma~3.11\,(iii)]{KarpukhinSchulz}, the map $u\nu\mapsto h_{u\nu}$ is $G$-equivariant.
Since $G$ acts by $L^2$-isometries and preserves $\DF(M)$, the orthogonal projection onto $\DF(M)$ is also $G$-equivariant.
Hence, $K$ is $G$-invariant and, denoting by $\cA_K$ the isomorphism class of the induced representation of $G$ on $K$, we obtain
\begin{align}\label{eqn:20261204b}
\Ind_\area(x)\oplus\Nul_\area(x)&\leq\cA_K\oplus\cA_{\mathrm{tt}}.
\end{align}
By \eqref{eqn:tt_decomposition} and the definition of $K$, for each $u\nu\in K$ there exists a unique smooth tangent vector field $Y_u$ on $M$ which is tangent to $\partial M$ along the boundary and satisfies $h_{Y_u}=-h_{u\nu}$.
By uniqueness of $Y_u$, the map $u\nu\mapsto V_u\vcentcolon=u\nu+Y_u$ is linear and $G$-equivariant.
Since both $\nu$ and $Y_u$ are orthogonal to $x$ on $M$ in the closed case, respectively on $\partial M$ in the free boundary case, the variation vector field $V_u$ is admissible.
Moreover, by linearity we have $h_{V_u}=h_{u\nu}+h_{Y_u}=0$ and hence \eqref{eqn:area_energy_comparison} yields
\begin{align*}
Q_\ener(V_u,V_u)&=Q_\jacobi(u,u)\leq0.
\end{align*}
Following \cite[Definition~2.5]{KarpukhinSchulz}, let $X_\spec^-$ denote the span of the $L^2(M,g)$-eigenfunctions of $Q_\spec$ with strictly negative eigenvalue and recall that $W$ denotes the subspace of $\ker Q_\spec$ consisting of functions which are $L^2$-orthogonal to the coordinate functions $x_1,\ldots,x_d$.
Let $\Pi$ denote the $L^2(M,g)$-orthogonal projection onto $X_\spec^-\oplus W$. 
As in the proof of \cite[Proposition~2.15]{KarpukhinSchulz}, we consider the linear map $P\colon K\to\Hom(\R^d,X_\spec^-\oplus W)$ given by
\begin{align*}
P(u\nu)(v)&\vcentcolon=\Pi\brt{V_u,v}, &
v&\in\R^d.
\end{align*}
Since $G$ acts by $L^2$-isometries and preserves $X_\spec^-\oplus W$, the projection $\Pi$ commutes with the group action and hence $P$ is $G$-equivariant.

For $u\nu\in\ker P$, the components $V_u^1,\ldots,V_u^d$ of $V_u$ are $L^2$-orthogonal to $X_\spec^-\oplus W$.
By the spectral decomposition of $Q_\spec$, we have $Q_\spec(v,v)\geq0$ for every smooth function $v$ which is $L^2$-orthogonal to $X_\spec^-$, with equality if and only if $v\in\ker Q_\spec$.
Hence, by \cite[Remark~2.6]{KarpukhinSchulz}, 
\begin{align*}
0&\leq\sum_{i=1}^dQ_\spec\bigl(V_u^i,V_u^i\bigr)
=Q_\ener(V_u,V_u)\leq0.
\end{align*}
Consequently, each component $V_u^i$ is in $\ker Q_\spec$ and hence, by $L^2$-orthogonality to $W$, is a linear combination of the coordinate functions $x_1,\ldots,x_d$.
Thus, $V_u=Bx$ for some matrix $B\in\R^{d\times d}$. 
Let $S\vcentcolon=\frac{1}{2}(B+B^\intercal)$ denote the symmetric part of $B$.
Then, given tangent vectors $Y,Z$ on $M$,
\begin{align*}
(dV_u\otimes dx+dx\otimes dV_u)(Y,Z)
&=\brt{BY,Z}+\brt{Y,BZ}
=2\brt{SY,Z}.
\end{align*}
Recalling $h_{V_u}=0$, we thus obtain by definition \eqref{eqn:metric_variation}
\begin{align*}
2\brt{SY,Z}&=\brt{dx,dV_u}_g\,g(Y,Z).
\end{align*}
Hence, the restriction of the symmetric bilinear form $\brt{S\cdot,\cdot}$ to each tangent plane of $M$ is proportional to the induced metric.

Suppose first that $M$ is closed.
Since $V_u$ is admissible, we have $\brt{Sx,x}=0$ on $M$.
Differentiating yields $\brt{Sx,Y}=0$ for every tangent vector $Y$ on $M$ and hence $Sx=f\nu$ for some smooth function $f$ on $M$.
Differentiating once more, we obtain
\begin{align*}
\brt{SY,Z}&=f\brt{d\nu(Y),Z}
\end{align*}
for all tangent vectors $Y,Z$ on $M$.
By minimality, the right-hand side is trace-free, while the left-hand side is proportional to the induced metric.
Hence, $f$ vanishes at every nonumbilic point of $M$.
Since $x(M)$ is not totally geodesic, $Sx$ thus vanishes on a nonempty open subset of $M$.
As $-\Delta_g(Sx)=2Sx$ on $M$ by \cite[Remark~2.7]{KarpukhinSchulz}, unique continuation implies that $Sx\equiv0$.
Consequently, $S=0$ since $x(M)$ spans $\R^4$.

Suppose now that $\partial M\neq\emptyset$.
Let $v_1,v_2,v_3\in\R^3$ be an orthonormal eigenbasis for $S$ with corresponding eigenvalues $\lambda_1,\lambda_2,\lambda_3\in\R$.
Since $x$ is a nonflat minimal immersion, its Gauß map has an image with nonempty interior.
Hence, there exists a point $p\in M$ such that $n_i\vcentcolon=\brt{\nu(p),v_i}\neq0$ for each $i\in\{1,2,3\}$.
Let $c\in\R$ be such that $\brt{SY,Z}=c\brt{Y,Z}$ for all $Y,Z\in dx(T_pM)$.
For any permutation $(i,j,k)$ of $(1,2,3)$, the vectors
\begin{align*}
Y&=n_jv_i-n_iv_j, &
Z&=n_kv_i-n_iv_k
\end{align*}
are in $dx(T_pM)$ and thus
$\lambda_i n_jn_k
=\brt{SY,Z}
=c\brt{Y,Z}
=cn_jn_k$.
Consequently, $\lambda_1=\lambda_2=\lambda_3=c$ and $S=c\,\mathrm{Id}$.
Since $V_u$ is admissible, we have $\brt{Sx,x}=0$ along $\partial M$ and hence $S=0$.

Thus, in either case, the matrix $B$ is skew-symmetric and $u=\brt{Bx,\nu}$.
Hence, $\ker P$ is a $G$-invariant subspace of the space of normal Jacobi fields induced by ambient rotations.
As shown in the proof of the lower bound for the nullity, the representation of $G$ on the space of normal Jacobi fields induced by ambient rotations has isomorphism class $\mathfrak{so}(\cA_\rho)$. 
On the other hand, since $P$ is $G$-equivariant, its image is a $G$-invariant subspace of $\Hom(\R^d,X_\spec^-\oplus W)$. 
By complete reducibility, $K$ is $G$-equivariantly isomorphic to $\ker P\oplus\operatorname{Im}P$ and hence
\begin{align*}
\cA_K&\leq\Hom\bigl(\cA_\rho,\Ind_\spec(x)\oplus\cA_W\bigr)
\oplus\mathfrak{so}(\cA_\rho).
\end{align*}
The claim then follows from estimate \eqref{eqn:20261204b}.
\end{proof} 

\section{Sharp upper bounds for Morse index and nullity}
\label{sec:upper}

We return to the setting of Section~\ref{sec:setup}, where $\Theta\subset\B^3$ denotes an arbitrary properly embedded, $\rho(G)$-invariant free boundary minimal surface of genus $1$ with $2$ boundary components
and where the isomorphism class $\cA_\rho$ is given by \eqref{eqn:cA_rho}. 
 
\paragraph{Transverse-traceless tensors.}
For each parity $\epsilon_1\epsilon_2\epsilon_3\in\{\pm\}^3$, the corresponding isotypic component of the space $\DF(\Theta)$ of symmetric bilinear forms satisfying \eqref{eqn:transverse-traceless} is given by
\begin{align}\label{eqn:DFr}
\DF^{\epsilon_1\epsilon_2\epsilon_3}(\Theta)&\vcentcolon=
\{h\in\DF(\Theta)\mid \reflection_i^*h=\epsilon_i h
\text{ for }i\in\{1,2,3\}\}.
\end{align}

\begin{proposition}
\label{prop:tt_tensors}
With the coordinate convention of Figure~\ref{fig:g1b2}, the isotypic components \eqref{eqn:DFr} have dimensions
\begin{align*}
\dim\DF^{+++}(\Theta)&=2,\\
\dim\DF^{-++}(\Theta)
=\dim\DF^{+-+}(\Theta)
=\dim\DF^{+--}(\Theta)
=\dim\DF^{---}(\Theta)&=1,\\
\dim\DF^{++-}(\Theta)
=\dim\DF^{--+}(\Theta)
=\dim\DF^{-+-}(\Theta)&=0.
\end{align*}
\end{proposition}  

\begin{proof}
By \cite[Lemma~A.5]{KarpukhinSchulz}, we have
$\dim\DF(\Theta)=6$.
We compute the character $\chi_{\mathrm{tt}}$ of the representation of $G$ on $\DF(\Theta)$ using the Eichler trace formula \cite[Theorem~A.7]{KarpukhinSchulz} on the Schottky double $\hat\Theta$ of genus $3$. 
Let $\iota$ denote the anti-holomorphic involution exchanging the two copies of $\Theta$ in $\hat\Theta$. 
By \cite[Lemma~A.6]{KarpukhinSchulz}, the elements of $G$ extend to $\hat\Theta$ and commute with $\iota$. 
For each nontrivial element $\gamma\in G$, we apply \cite[Theorem~A.7]{KarpukhinSchulz} to the holomorphic involution $T=\gamma$ if $\gamma$ preserves the orientation of $\Theta$ and to $T=\gamma\iota$ otherwise.
Since $T$ is an involution, its derivative at each fixed point equals $-1$ and hence
\begin{align*}
\chi_{\mathrm{tt}}(\gamma)
&=\sum_{p\in\Fix(T)}\frac{(-1)^2}{1-(-1)}
=\frac{1}{2}\abs[\big]{\Fix(T)}.
\end{align*}
By Corollary~\ref{cor:relative_orientation}, each of the three reflections 
$\reflection_1$, $\reflection_2$, $\reflection_3$ reverses the orientation of $\Theta$.
For orientation-reversing elements $\gamma\in G$, the fixed points of $\gamma\iota$ coincide with the fixed points of $\gamma$ along $\partial\Theta$.
By Proposition~\ref{prop:fundamental_domain}, each of $\reflection_1$ and $\reflection_3$ fixes four points along $\partial\Theta$, whereas neither $\reflection_2$ nor $\reflection_1\reflection_2\reflection_3$ has any fixed points along $\partial\Theta$.
The three nontrivial orientation-preserving elements of $G$ act by rotations through angle $\pi$ about the coordinate axes.
By Proposition~\ref{prop:fundamental_domain}, the surface $\Theta$ intersects the $x_1$-axis at four points, the $x_2$-axis at two points and is disjoint from the $x_3$-axis.
Each of these intersection points lies in the interior of $\Theta$ and thus gives rise to two fixed points on $\hat\Theta$.
In summary, denoting the neutral element in $G$ by $e$, 
\begin{align*}
\chi_{\mathrm{tt}}(e)&=6, & 
\chi_{\mathrm{tt}}(\reflection_1)&=2, & 
\chi_{\mathrm{tt}}(\reflection_2)&=0, & 
\chi_{\mathrm{tt}}(\reflection_3)&=2, 
\\
\chi_{\mathrm{tt}}(\reflection_1\reflection_2)&=0, & 
\chi_{\mathrm{tt}}(\reflection_1\reflection_3)&=2, & 
\chi_{\mathrm{tt}}(\reflection_2\reflection_3)&=4, & 
\chi_{\mathrm{tt}}(\reflection_1\reflection_2\reflection_3)&=0.
\end{align*}
The claims now follow from the character pairing formula (cf.~\cite[(4.4)]{KarpukhinSchulz} and \cite[Theorems~4--5]{Serre1977})
\begin{align*}
\dim\DF^r(\Theta)
&=\frac{1}{8}\sum_{\gamma\in G}\chi_{\mathrm{tt}}(\gamma)r(\gamma)
\end{align*}
for each parity $r\in\{\pm\}^3$. 
For instance,
\begin{align*}
\dim\DF^{+++}(\Theta)
&=\frac{1}{8}(6+2+2+2+4)=2,\\
\dim\DF^{-++}(\Theta)
&=\frac{1}{8}(6-2+2-2+4)=1,\\
\dim\DF^{++-}(\Theta)
&=\frac{1}{8}(6+2-2-2-4)=0. \qedhere
\end{align*}
\end{proof}

The following lemma is a consequence of Theorem~\ref{thm:equivariant_index_nullity_bounds} applied to the inclusion $x\colon\Theta\hookrightarrow\B^3$.
 
\begin{lemma}
\label{lem:index_nullity_bounds}
For every parity $r\in\{\pm\}^3$, we have 
$\ind_\area^{r}(\Theta)+\nul_\area^{r}(\Theta)
\leq1+\dim\DF^{r}(\Theta)$. 
Moreover, 
\begin{align*}
\ind_\area^{+++}(\Theta)+\nul_\area^{+++}(\Theta)
&\leq\dim\DF^{+++}(\Theta), \\
\ind_\area^{---}(\Theta)+\nul_\area^{---}(\Theta)
&\leq\dim\DF^{---}(\Theta).
\end{align*}
\end{lemma}

\begin{proof}
Since $\ind_\spec(\Theta)=1$ by Lemma~\ref{lem:Steklov} and $Q_\spec$ is negative definite on the space of constant functions, we have $\Ind_\spec(x)=(+++)$.
Moreover, $\nul_\spec(\Theta)=3$ by Lemma~\ref{lem:Steklov} and hence $\cA_W=0$ in Theorem~\ref{thm:equivariant_index_nullity_bounds}.
Since $\rho$ is orthogonal, $\Hom(\cA_\rho,\Ind_\spec(x))=\cA_\rho$.
Conjugation by $\rho(\reflection_i)$ changes the signs of the off-diagonal entries in the $i$th row and column of a skew-symmetric matrix and leaves all other entries unchanged.
Consequently,
\begin{align*}
\mathfrak{so}(\cA_\rho)&=(+--)\oplus(-+-)\oplus(--+).
\end{align*}
By the decomposition \eqref{eqn:cA_rho} of $\cA_\rho$, the direct sum $\cA_\rho\oplus\mathfrak{so}(\cA_\rho)$ thus contains each of the six parities other than $+++$ and $---$ exactly once.
Since $\nu$ is $G$-equivariant by Corollary~\ref{cor:relative_orientation}, a scalar function $u$ and the corresponding normal vector field $u\nu$ have the same parity.
The claims thus follow from Theorem~\ref{thm:equivariant_index_nullity_bounds}.
\end{proof}

Combining Lemma~\ref{lem:index_nullity_bounds} with Proposition~\ref{prop:tt_tensors}, we obtain
\begin{align}
\notag
\ind_\area^{-++}(\Theta)+\nul_\area^{-++}(\Theta)&\leq2, &
\ind_\area^{+--}(\Theta)+\nul_\area^{+--}(\Theta)&\leq2,
\\[.5ex]\label{eqn:area_index_nullity_bounds}
\ind_\area^{+-+}(\Theta)+\nul_\area^{+-+}(\Theta)&\leq2, &
\ind_\area^{-+-}(\Theta)+\nul_\area^{-+-}(\Theta)&\leq1,
\\[.5ex]\notag
\ind_\area^{++-}(\Theta)+\nul_\area^{++-}(\Theta)&\leq1, &
\ind_\area^{--+}(\Theta)+\nul_\area^{--+}(\Theta)&\leq1,
\\[.5ex]\notag
\ind_\area^{+++}(\Theta)+\nul_\area^{+++}(\Theta)&\leq2, &
\ind_\area^{---}(\Theta)+\nul_\area^{---}(\Theta)&\leq1.
\end{align}
By Lemma~\ref{lem:induced_jacobi}\,\ref{lem:induced_jacobi-iv}, we have $\nul_\area^r(\Theta)\geq1$ for each $r\in\{+--,-+-,--+\}$. 
Moreover, by Lemma~\ref{lem:boundary_conditions} and \eqref{eqn:area_index_nullity_bounds}, we have
$\ind_\area^{+--}(\Theta)+\nul_\area^{+--}(\Theta)
\leq\ind_\area^{++-}(\Theta)\leq1$. 
Consequently,  
\begin{align}\label{eqn:double_odd_indices}
\begin{aligned}
\ind_\area^{+--}(\Theta)=
\ind_\area^{-+-}(\Theta)=
\ind_\area^{--+}(\Theta)&=0, 
\\[.5ex]
\nul_\area^{+--}(\Theta)=
\nul_\area^{-+-}(\Theta)=
\nul_\area^{--+}(\Theta)&=1.
\end{aligned}
\end{align}
Lemma~\ref{lem:boundary_conditions} also implies 
\begin{align}\label{eqn:triple_odd_indices}
\ind_\area^{---}(\Theta)+\nul_\area^{---}(\Theta)
&\leq\ind_\area^{+--}(\Theta)=0.
\end{align}

To sharpen the bound in \eqref{eqn:area_index_nullity_bounds} for the parity $+-+$, we first consider the corresponding Dirichlet problem and recall Lemma~\ref{lem:parity_indices} about the reduction to the fundamental domain $\tilde\Theta$ defined in \eqref{eqn:fundamental_domain}.

\begin{lemma}
\label{lem:fixed_boundary}
We have $\ind_\fixed^{+-+}(\Theta)=\nul_\fixed^{+-+}(\Theta)=0$.
\end{lemma}

\begin{proof}
By Corollary~\ref{cor:graphicality}, we may assume that the function $\nu_2$ defined in \eqref{eqn:test_functions} is positive in the interior of $\tilde\Theta$ and along the interior of the free boundary edge $\gamma_4$.
Let $\lambda_1$ denote the first eigenvalue of the quadratic form $\tilde Q_\jacobi$ defined as in \eqref{eqn:20261104b} on $\mathcal W_\fixed^{+-+}$ and let $v$ be a corresponding eigenfunction in the sense that for every $w\in\mathcal W_\fixed^{+-+}$
\begin{align*}
\tilde Q_\jacobi(v,w)&=\lambda_1\int_{\tilde\Theta}vw. 
\end{align*} 
Then $-\Delta_g v-\abs{\II}^2v=\lambda_1 v$ in $\tilde\Theta$, and since $v$ is a first eigenfunction we may assume $v>0$ in the interior of $\tilde\Theta$. 
By Lemma~\ref{lem:parity_indices}, the reflection extension $\hat v$ of $v$ to $\Theta$ with parity $+-+$ is a smooth eigenfunction of the Dirichlet problem on $\Theta$. 
Since $\hat v$ vanishes along $\partial\Theta$, 
Lemma~\ref{lem:induced_jacobi}\,\ref{lem:induced_jacobi-i} and the reflection symmetry imply
$0=Q_\jacobi(\hat v,\nu_2)=8\tilde Q_\jacobi(v,\nu_2)$. 
Integration by parts then yields 
\begin{align}\label{eqn:20261204c}
0=\tilde Q_\jacobi(v,\nu_2)
&=\int_{\tilde\Theta}\bigl(\brt{\nabla v,\nabla \nu_2}-\abs{\II}^2v\nu_2\bigr)
=\lambda_1\int_{\tilde\Theta}\nu_2v
+\int_{\gamma_4}\nu_2\partial_\eta v,
\end{align}
where $\eta$ denotes the outward unit conormal along $\partial\tilde\Theta$ and where we used that $\nu_2$ vanishes along the edge $\gamma_2$ of $\partial\tilde\Theta$ and $\partial_\eta v$ vanishes along $\gamma_1\cup\gamma_3^-\cup\gamma_3^+$. 

Since $v$ satisfies the elliptic equation
$\Delta_g v+(\abs{\II}^2+\lambda_1)v=0$,
is positive in the interior of $\tilde\Theta$ and vanishes along $\gamma_4$,
the Hopf boundary point lemma \cite[Lemma~3.4]{GilbargTrudinger1983} yields $\partial_\eta v<0$ along the interior of $\gamma_4$. 
Since $\nu_2$ is positive in the interior of $\tilde\Theta$ and along the interior of $\gamma_4$, equation \eqref{eqn:20261204c} implies $\lambda_1>0$, which proves the claims. 
\end{proof}

\paragraph{Nodal domains.}
We will show that the second eigenvalue of the quadratic form $\tilde Q_\jacobi$ on $\mathcal W^{+-+}$ is positive by studying the nodal domains of the corresponding eigenfunctions. 
Let $\varphi\in\mathcal W^{+-+}$ be an $L^2$-eigenfunction of $\tilde Q_\jacobi$ with eigenvalue $\lambda$.
By Lemma~\ref{lem:parity_indices}, $\varphi$ is smooth up to the boundary of $\tilde\Theta$.  
Each connected component of $\{x\in\tilde\Theta\mid\varphi(x)\neq0\}$ is called a \emph{nodal domain} of $\varphi$. 
Note that nodal domains are relatively open in $\tilde\Theta$ and may contain boundary points of $\tilde\Theta$. 
 
\begin{lemma}
\label{lem:nodal}
Let $\varphi\in\mathcal W^{+-+}$ be an eigenfunction of the quadratic form $\tilde Q_\jacobi$ defined in \eqref{eqn:20261104b} with eigenvalue $\lambda\leq0$.  
Then every nodal domain of $\varphi$ intersects each of the three sets 
\[
\gamma_1,~\gamma_4,~\gamma_3^-\cup\gamma_3^+\subset\partial\tilde\Theta.
\]
\end{lemma}

\begin{proof}
Let $U\subseteq\tilde\Theta$ be a nodal domain of $\varphi$ and let $u\colon\tilde\Theta\to\R$ be given by 
\begin{align*}
u(x)=\begin{cases}\varphi(x) & \text{ if }x\in U, \\
0 & \text{else.}
\end{cases}
\end{align*}
Then $u\in\mathcal W^{+-+}$ since $\varphi$ vanishes along the relative boundary of $U$ in $\tilde\Theta$, and 
\begin{align}
\label{eqn:nodal_domain}
\tilde Q_\jacobi(u,u)
&=\tilde Q_\jacobi(\varphi,u)
=\lambda\int_U\varphi^2\leq0.
\end{align}
If $U\cap\gamma_4=\emptyset$, then $u\in\mathcal W_\fixed^{+-+}$, and \eqref{eqn:nodal_domain} contradicts Lemma~\ref{lem:fixed_boundary} (recalling Lemma~\ref{lem:parity_indices}).  

If $U\cap\gamma_1=\emptyset$ or $U\cap(\gamma_3^-\cup\gamma_3^+)=\emptyset$, then $u\in\mathcal W^r$ for $r=--+$ respectively $r=+--$. 
In both cases, the quadratic form $\tilde Q_\jacobi$ is nonnegative on $\mathcal W^r$ by \eqref{eqn:double_odd_indices} and Lemma~\ref{lem:parity_indices}. 
Hence, $\tilde Q_\jacobi(u,u)=0$ and \eqref{eqn:nodal_domain} implies $\lambda=0$.
By polarisation, $u$ is in the kernel of $\tilde Q_\jacobi$ restricted to $\mathcal W^r$. 
If $U$ is the only nodal domain of $\varphi$, then $\varphi$ has constant sign.
The strong maximum principle and the Hopf boundary point lemma, together with the Neumann boundary conditions along $\gamma_1\cup\gamma_3^-\cup\gamma_3^+$, imply that $U\cap\gamma_1\neq\emptyset$ and $U\cap(\gamma_3^-\cup\gamma_3^+)\neq\emptyset$, a contradiction.
Otherwise, $u$ vanishes on a nonempty open subset of the interior of $\tilde\Theta$, and elliptic regularity and unique continuation imply $u=0$, again a contradiction.
\end{proof}

\begin{lemma}
\label{lem:+-+}
We have $\ind_\area^{+-+}(\Theta)=1$ and $\nul_\area^{+-+}(\Theta)=0$.
\end{lemma}

\begin{proof}
Let $\lambda_1\leq\lambda_2\leq\ldots$ denote the $L^2(\tilde\Theta)$-eigenvalues counted with multiplicity of the quadratic form $\tilde Q_\jacobi$ defined as in \eqref{eqn:20261104b} restricted to the space $\mathcal W^{+-+}$. 
By Lemma~\ref{lem:induced_jacobi}\,\ref{lem:induced_jacobi-i} and Lemma~\ref{lem:parity_indices}, we have $\lambda_1<0$.
It thus suffices to prove $\lambda_2>0$. 

\begin{figure}%
\centering 
\begin{tikzpicture}[line cap=round,line join=round,baseline={(0,1)},scale=5]
\coordinate(P1)at(90:0.75);
\coordinate(P2)at(90:0.25);
\coordinate(P3)at( 0:0.3);
\coordinate(P4)at( 0:0.7);
\coordinate(P5)at(12:1);
\fill[black!20]
(P1)to(P2)
to[out=0,in=90](P3)
to(P4)
to[out=90,in=180](P5)
to[out=90,in=0]cycle
;
\draw[FarbeA,ultra thick]
(P2)to[out=0,in=90]node[midway,below left]{$\gamma_3^-$}(P3)
(P4)to[out=90,in=180]node[midway,below right]{$\gamma_3^+$}
coordinate[pos=0.5](q'')
(P5)
;
\draw[FarbeC,ultra thick]
(P3)to node[midway,below]{$\gamma_2$}(P4)
;
\draw[FarbeB,ultra thick]
(P1)to node[midway,left]{$\gamma_1$}
coordinate[pos=0.8](p')
coordinate[pos=0.3](p'')
(P2)
;
\draw[black,ultra thick]
(P5)to[out=90,in=0]
node[midway,above]{$\gamma_4$}
coordinate[pos=0.3](q')
(P1)
;
\draw(45:0.6)node[above=1ex]{$\tilde\Theta$};
\draw plot[bullet](p')node[above right]{$p'$};
\draw plot[bullet](q')node[anchor=60]{$q'$};
\draw plot[bullet](p'')node[above right]{$p''$};
\draw plot[bullet](q'')node[above]{$q''$};
\draw[dotted,semithick]
(p')to[out=-20,in=180](q')
(p'')to[out=-20,in=180](q'');
\end{tikzpicture}
\caption{Points $p',q'\in U'$ and $p'',q''\in U''$ along the boundary of $\tilde\Theta$ in the proof of Lemma~\ref{lem:+-+}.}%
\label{fig:+-+}%
\end{figure}
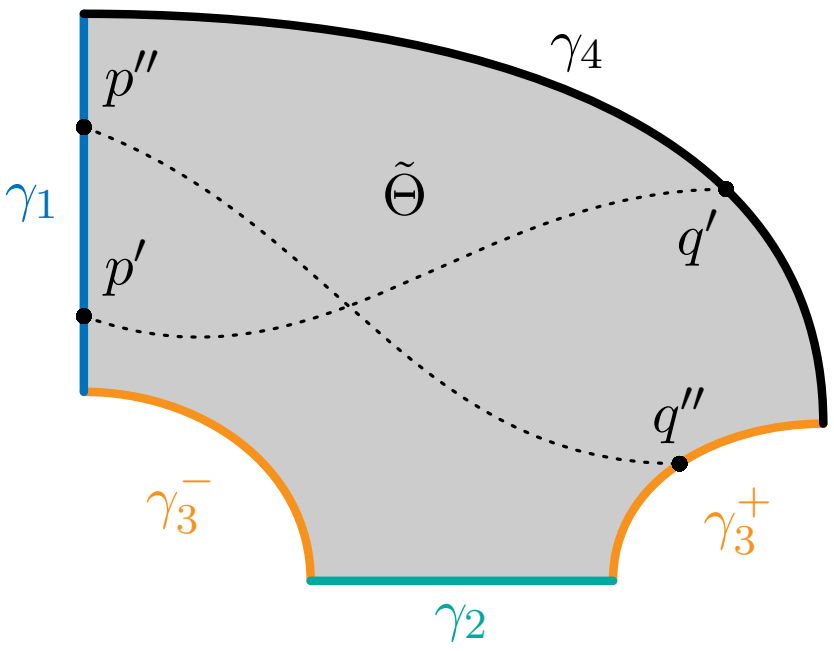 

Towards a contradiction suppose that $\lambda_2\leq0$ and let $\varphi\in\mathcal W^{+-+}$ be a corresponding eigenfunction which is $L^2$-orthogonal to a positive first eigenfunction. 
Then $\varphi$ changes sign and thus has at least two distinct nodal domains 
$U',U''\subset\tilde\Theta$. 
By Lemma~\ref{lem:nodal}, both $U'$ and $U''$ intersect each of $\gamma_1$, $\gamma_4$ and $\gamma_3^-\cup\gamma_3^+$. 
We claim that this is impossible for elementary topological reasons. 
Indeed, since nodal domains are relatively open in $\tilde\Theta$, we may choose points 
\begin{align*}
p'&\in U'\cap\gamma_1, &
p''&\in U''\cap\gamma_1
\intertext{in the interior of the edge $\gamma_1$.
After relabelling $U'$ and $U''$ if necessary, we may assume that $p'$ precedes $p''$ when traversing the edge $\gamma_1$ towards the edge $\gamma_4$.
Moreover, we may choose points}
q'&\in U'\cap\gamma_4, &
q''&\in U''\cap(\gamma_3^-\cup\gamma_3^+)
\end{align*}
in the interiors of the respective edges.
By Proposition~\ref{prop:fundamental_domain}, the points $p',p'',q',q''$ occur in this cyclic order along $\partial\tilde\Theta$, as visualised in Figure~\ref{fig:+-+}.
Since $U'$ and $U''$ are path-connected subsets of the topological disc $\tilde\Theta$, the Jordan curve theorem implies that a path in $U'$ connecting $p'$ to $q'$ intersects any path in $U''$ connecting $p''$ to $q''$.
This contradicts $U'\cap U''=\emptyset$ and thus completes the proof.
\end{proof}
 
\begin{proposition}
\label{prop:upper_bounds}
We have $\ind_\area(\Theta)\leq6$ and $\ind_\area(\Theta)+\nul_\area(\Theta)\leq9$.
\end{proposition}

\begin{proof}
By \eqref{eqn:area_index_nullity_bounds}, we have
\begin{align*}
\ind_\area^{-++}(\Theta)+\nul_\area^{-++}(\Theta)&\leq2, \\[.5ex]
\ind_\area^{++-}(\Theta)+\nul_\area^{++-}(\Theta)&\leq1, \\[.5ex]
\ind_\area^{+++}(\Theta)+\nul_\area^{+++}(\Theta)&\leq2.
\end{align*}
Lemma~\ref{lem:+-+} states that 
$\ind_\area^{+-+}(\Theta)=1$ and $\nul_\area^{+-+}(\Theta)=0$.  
By \eqref{eqn:double_odd_indices}, we have
\begin{align*}
\ind_\area^{+--}(\Theta)=
\ind_\area^{-+-}(\Theta)=
\ind_\area^{--+}(\Theta)&=0, \\[.5ex]
\nul_\area^{+--}(\Theta)=
\nul_\area^{-+-}(\Theta)=
\nul_\area^{--+}(\Theta)&=1.
\end{align*}
Finally, by \eqref{eqn:triple_odd_indices}, we have
$\ind_\area^{---}(\Theta)=0=\nul_\area^{---}(\Theta)$. 
Summing the respective bounds over all eight parities proves the claims.
\end{proof}

\section{Sharp lower Morse index bounds}

In this section we show $\ind_\area(\Theta)\geq6$ and conclude the proof of Theorem~\ref{thm:main}. 
Since $\ind_\area^{+-+}(\Theta)=1$ by Lemma~\ref{lem:+-+} and $\ind_\area^{++-}(\Theta)\geq1$ by Lemma~\ref{lem:induced_jacobi}\,\ref{lem:induced_jacobi-i}, it suffices to prove 
\begin{align*}
\ind_\area^{+++}(\Theta)&\geq2, &
\ind_\area^{-++}(\Theta)&\geq2.
\end{align*}
The $G$-equivariant Morse index introduced in \cite[Definition~2.5]{FranzKetoverSchulz} is defined by restricting the second variation of area to $G$-equivariant normal vector fields.
Since the unit normal vector field $\nu$ on $\Theta$ is $G$-equivariant by Corollary~\ref{cor:relative_orientation}, a normal vector field $u\nu$ is $G$-equivariant if and only if the function $u$ has parity $+++$.
Consequently, the $G$-equivariant Morse index of $\Theta$ coincides with $\ind_\area^{+++}(\Theta)$.
For completeness, we include a short proof of the following known lower bound.  

\begin{lemma}[{\cite[Proposition~3.4]{FranzKetoverSchulz}}]
\label{lem:+++}
We have $\ind_\area^{+++}(\Theta)\geq2$. 
\end{lemma}

\begin{proof}
By Lemma~\ref{lem:induced_jacobi}, the function $x^\perp$ defined in \eqref{eqn:test_functions} is a Dirichlet Jacobi field of parity $+++$ which changes sign on $\tilde\Theta$.
Since a first eigenfunction of the corresponding Dirichlet problem on $\tilde\Theta$ does not change sign, we have $\ind_\fixed^{+++}(\Theta)\geq1$ and $\nul_\fixed^{+++}(\Theta)\geq1$.
Lemma~\ref{lem:boundary_conditions} thus yields
\begin{align*}
\ind_\area^{+++}(\Theta)
&\geq\ind_\fixed^{+++}(\Theta)+\nul_\fixed^{+++}(\Theta)\geq2. \qedhere
\end{align*}
\end{proof}

The relationship between Dirichlet, Robin and Steklov eigenvalues of the Laplacian is classical, see e.\,g.~\cite{Friedlander1991}. 
In the context of free boundary minimal surfaces, it is explicitly stated in \cite[Theorem~1.2]{Tran2020}, which characterises the (full) Morse index in terms of the corresponding fixed-boundary index and nullity and the spectrum of the Dirichlet-to-Neumann operator associated with the Jacobi operator. 
The following statement can be seen as a corollary of an equivariant version of~\cite[Theorem~1.2]{Tran2020}, for which we include a concise self-contained proof.

\begin{lemma}
\label{lem:fixed_boundary_lower_bound}
We have $\ind_\area^{-++}(\Theta)\geq1+\ind_\fixed^{-++}(\Theta)$.
\end{lemma}

\begin{proof}
By Lemma~\ref{lem:parity_indices}, there exists a subspace $X$ of $\mathcal W_\fixed^{-++}$ of dimension $\ind_\fixed^{-++}(\Theta)$ on which the quadratic form $\tilde Q_\jacobi$ defined in \eqref{eqn:20261104b} is negative definite.
By Lemma~\ref{lem:induced_jacobi}\,\ref{lem:induced_jacobi-i}, the restriction of $\nu_1$ to $\tilde\Theta$ is in $\mathcal W^{-++}$ and satisfies
\begin{align*}
\tilde Q_\jacobi(\nu_1,\nu_1)&<0, &
\tilde Q_\jacobi(\nu_1,u)&=0
\end{align*}
for every $u\in X$, by reflection symmetry. 
Consequently, the quadratic form $\tilde Q_\jacobi$ is negative definite on the $(1+\dim X)$-dimensional subspace of $\mathcal W^{-++}$ spanned by $\nu_1$ and $X$. 
The claim thus follows from Lemma~\ref{lem:parity_indices}.
\end{proof}

\begin{lemma}
\label{lem:ind-++}
We have $\ind_\fixed^{-++}(\Theta)\geq1$.
\end{lemma}

\begin{proof}
By Lemma~\ref{lem:parity_indices}, it suffices to construct a nonzero function $w\in\mathcal W_\fixed^{-++}$ satisfying
\begin{align*} 
\tilde Q_\jacobi(w,w)&=0
\end{align*}
and vanishing on a nonempty open subset of the interior of $\tilde\Theta$. 
Indeed, if $\tilde Q_\jacobi$ were nonnegative on $\mathcal W_\fixed^{-++}$, polarisation would imply
$\tilde Q_\jacobi(w,u)=0$ for every $u\in\mathcal W_\fixed^{-++}$. 
In particular, $w$ would be a weak solution of the Jacobi equation in the interior of $\tilde\Theta$.
By elliptic regularity and unique continuation, this contradicts the nontriviality of $w$.

Let $\kappa\vcentcolon=\II(\tau,\tau)$ denote the signed geodesic curvature of the curve $\gamma_4\subset\Sp^2$, where $\tau$ denotes the unit tangent along $\gamma_4$.
We distinguish the following two cases.

\emph{Case 1: $\kappa$ changes sign.}
Since $\partial\Theta$ is a curvature line by the free boundary condition (see \cite[Appendix~E]{CarlottoSchulzWiygul2025Stackings}), there exists an umbilic in the interior of $\gamma_4$. 
Its orbit under the reflection group consists of eight distinct umbilics.
By \cite[Proposition~E.1]{CarlottoSchulzWiygul2025Stackings}, these are all the umbilics of $\Theta$, each of order one (see Figure~\ref{fig:g1b2}). 
In particular, $\Theta$ does not have any interior umbilics. 
Let $c\colon[0,\ell]\to\R^3$ be an arclength parametrisation of $\gamma_1=\tilde\Theta\cap\{x_1=0\}$ from the $x_2$-axis to $\gamma_4$.
By Proposition~\ref{prop:fundamental_domain} and the free boundary condition, for some $0<a<1$ and $0<\alpha<\frac{\pi}{2}$ we have
\begin{align*}
c(0)&=(0,a,0), &
c'(0)&=(0,0,1), &
c(\ell)&=(0,\cos\alpha,\sin\alpha)=c'(\ell).
\end{align*}
As shown above, $\gamma_1$ contains no umbilics of $\Theta$ in its interior.
By reflection symmetry, $\gamma_1$ is an intrinsic geodesic and a curvature line of $\Theta$.
Its signed curvature $k\vcentcolon=\brt{e_1,c''\times c'}$ therefore equals one of the principal curvatures of $\Theta$ up to sign, and cannot vanish in $\interval{0,\ell}$ by minimality.
Together with the straight segment from $(0,a,0)$ to $(0,1,0)$ and the unit-circular arc from $(0,1,0)$ to $c(\ell)$, the curve $\gamma_1$ bounds a triangular domain $D\subset\{x_1=0\}$. 
Applying the Gauß--Bonnet theorem to $D$, whose three exterior angles all equal $\frac{\pi}{2}$, we obtain
\begin{align*}
\int_0^\ell k(s)\,ds&=2\pi
-\frac{3\pi}{2}
-\alpha>0.
\end{align*}
Since $k$ is continuous and nowhere vanishing in $\interval{0,\ell}$, we obtain $k>0$ in $\interval{0,\ell}$. 
Hence, the tangent angle of $c$ decreases from $\frac{\pi}{2}$ to $\alpha$. 
As $\gamma_1$ lies in the first quadrant of the $x_2x_3$-plane, this implies $\brt{c,c'}>0$ in $\interval{0,\ell}$. 
Consequently,
\begin{align*}
\frac{d}{ds}\brt[\big]{e_1,c\times c'}&=-k\brt{c,c'}<0,
&
\brt[\big]{e_1,c(\ell)\times c'(\ell)}&=0.
\end{align*}
Hence $\brt{e_1,c\times c'}>0$ on $\Interval{0,\ell}$.
Since $\nu$ is a unit normal to $\gamma_1$ in the plane $\{x_1=0\}$, we have
\begin{align*}
x^\perp\circ c&=\pm\brt{e_1,c\times c'}.
\end{align*}
After reversing $\nu$ if necessary, we may assume that $x^\perp\leq0$ along $\gamma_1$.
Consider the function $w\vcentcolon=\max\{x^\perp,0\}$ on $\tilde\Theta$. 
Since $x^\perp=0$ along $\gamma_4$, we have $w\in\mathcal W_\fixed^{-++}$.
By Lemma~\ref{lem:induced_jacobi}\,\ref{lem:induced_jacobi-iii}, $w$ is nonzero and vanishes on a nonempty open subset of the interior of $\tilde\Theta$.
Let $\hat w$ denote the reflection extension of $w$ with parity $+++$.
By Lemma~\ref{lem:induced_jacobi}\,\ref{lem:induced_jacobi-ii} and reflection symmetry, we obtain
\begin{align*}
\tilde Q_\jacobi(w,w)
&=\tilde Q_\jacobi(x^\perp,w)
=\frac18 Q_\jacobi(x^\perp,\hat w)=0.
\end{align*}
\emph{Case 2: $\kappa$ does not change sign.}
Let $C$ be the boundary component of $\Theta$ obtained by reflecting $\gamma_4$ across the planes $\{x_1=0\}$ and $\{x_3=0\}$.
Since $\gamma_4$ does not intersect $\{x_2=0\}$, we have $C\subset\{x_2>0\}$.
Since $\kappa$ does not change sign, $C$ being embedded and contained in an open hemisphere bounds a geodesically convex disc $D\subset\Sp^2$ which is invariant under $\reflection_1$. 
After reversing $\nu$ if necessary, we may assume that $\nu$ is the inward unit conormal of $D$ along $C$.
By geodesic convexity, we have $\brt{\nu(x),y}\geq0$ for all $x\in C$ and $y\in D$. 
In particular, for $x\in\gamma_4$ with $x_1>0$ and $y=\reflection_1x\in C$ we obtain 
\begin{align*}
0&\leq\brt{\nu(x),\reflection_1x}
=\brt{\nu(x),x-2x_1e_1}
=-2x_1\nu_1(x).
\end{align*}
Hence $\nu_1\leq0$ along $\gamma_4$.
Consider the function $w\vcentcolon=\max\{\nu_1,0\}$ on $\tilde\Theta$.
Since $\nu_1=0$ along $\gamma_1$, we have $w\in\mathcal W_\fixed^{-++}$.
By Lemma~\ref{lem:induced_jacobi}\,\ref{lem:induced_jacobi-iii}, $w$ is nonzero and vanishes on a nonempty open subset of the interior of $\tilde\Theta$.
Let $\hat w$ denote the reflection extension of $w$ with parity $-++$.
By Lemma~\ref{lem:induced_jacobi}\,\ref{lem:induced_jacobi-i} and reflection symmetry, we obtain
\begin{align*}
\tilde Q_\jacobi(w,w)
&=\tilde Q_\jacobi(\nu_1,w)
=\frac18 Q_\jacobi(\nu_1,\hat w)=0.
\qedhere
\end{align*}
\end{proof}

\begin{proof}[Proof of Theorem~\ref{thm:main}]
By Lemmata~\ref{lem:fixed_boundary_lower_bound} and~\ref{lem:ind-++}, we have $\ind_\area^{-++}(\Theta)\geq2$.
Lemma~\ref{lem:induced_jacobi}\,\ref{lem:induced_jacobi-i} implies $\ind_\area^{++-}(\Theta)\geq1$. 
Together with Lemmata~\ref{lem:+++} and \ref{lem:+-+}, we then obtain 
\begin{align*}
\ind_\area(\Theta)
&\geq\ind_\area^{+++}(\Theta)+\ind_\area^{-++}(\Theta)
+\ind_\area^{+-+}(\Theta)+\ind_\area^{++-}(\Theta)
\geq2+2+1+1=6.
\end{align*}
Lemma~\ref{lem:induced_jacobi}\,\ref{lem:induced_jacobi-iv} yields $\nul_\area(\Theta)\geq3$. 
With the upper bounds in Proposition~\ref{prop:upper_bounds} we then conclude
\begin{align*}
\ind_\area(\Theta)&=6, &
\nul_\area(\Theta)&=3. \qedhere
\end{align*}
\end{proof}

%===== BIBLIOGRAPHY ==================================================

\setlength{\parskip}{.25ex plus 1pt minus 2pt}
\bibliography{fbms-bibtex}

\printaddress

\end{document}